\documentclass[11pt,reqno]{amsart}
\usepackage[T1]{fontenc}
\usepackage{lmodern}
\usepackage{amsmath,amssymb,amsthm}
\usepackage[unicode,hidelinks,bookmarksnumbered]{hyperref}
\usepackage{microtype}
\ifdefined\pdfglyphtounicode
  \pdfglyphtounicode{parenleftbig}{0028}\pdfglyphtounicode{parenrightbig}{0029}
  \pdfglyphtounicode{parenleftBig}{0028}\pdfglyphtounicode{parenrightBig}{0029}
  \pdfglyphtounicode{parenleftbigg}{0028}\pdfglyphtounicode{parenrightbigg}{0029}
\fi
\newcommand{\Q}{\mathbf{Q}}
\newcommand{\Z}{\mathbf{Z}}
\newcommand{\F}{\mathbf{F}}
\newcommand{\C}{\mathbf{C}}
\DeclareMathOperator{\Iso}{Iso}
\DeclareMathOperator{\Hom}{Hom}
\DeclareMathOperator{\Cl}{Cl}
\DeclareMathOperator{\cs}{cs}
\newtheorem{theorem}{Theorem}[section]
\newtheorem{proposition}[theorem]{Proposition}
\newtheorem{lemma}[theorem]{Lemma}
\newtheorem{corollary}[theorem]{Corollary}
\newtheorem{conjecture}[theorem]{Conjecture}
\theoremstyle{remark}
\newtheorem{remark}[theorem]{Remark}
\theoremstyle{plain}
\newtheorem*{introtheoremunconditional}{Theorem (Unconditional result)}
\newtheorem*{introtheoremA}{Theorem A (Theorem~\ref{thm:pro-p})}
\newtheorem*{introtheoremB}{Theorem B (Theorem~\ref{thm:main})}
\newtheorem*{introcorollaryC}{Corollary C (Corollary~\ref{cor:nil})}
\numberwithin{equation}{section}

\title[The pro-\(p\) anabelian geometry of number fields]{The pro-\(p\) anabelian geometry of number fields with a complex prime}
\author{Ryoji Shimizu}
\address{Institute of Science Tokyo, 2-12-1 Ookayama, Meguro-ku, Tokyo 152-8550, Japan}
\email{shimizu.r.ap@m.titech.ac.jp}
\date{}
\hypersetup{pdftitle={The pro-p anabelian geometry of number fields with a complex prime},pdfauthor={Ryoji Shimizu}}
\begin{document}
\begin{abstract}
Let \(p\) be a prime number and assume the weak \(p\)-adic Schanuel
conjecture. Let \(K_1\) and \(K_2\) be number fields, and write
\(K_i^{(p)}\) for the maximal pro-\(p\) Galois extension of \(K_i\).
We prove the following pro-\(p\) version of the Neukirch--Uchida theorem.
If \(p=2\) or at least one of \(K_1,K_2\) has a complex prime, then every
topological isomorphism
\(G(K_1^{(p)}/K_1)\xrightarrow{\sim}G(K_2^{(p)}/K_2)\)
is induced by a unique field isomorphism
\(\tau:K_2^{(p)}\xrightarrow{\sim}K_1^{(p)}\) with \(\tau(K_2)=K_1\).
More generally, the same assertion holds for \(p\)-closed Galois
extensions \(\Omega_i/K_i\) if at least one of \(\Omega_1,\Omega_2\)
has a complex prime.
\end{abstract}

\maketitle
\setcounter{tocdepth}{1}
\tableofcontents
\setcounter{tocdepth}{2}
\setcounter{section}{-1}
\section{Introduction}
The Neukirch--Uchida theorem asserts that every topological isomorphism
between the absolute Galois groups of two number fields is induced by a
unique isomorphism of their algebraic closures carrying one base field
onto the other (cf.~\cite{Neu,Uch}). Fix a prime number \(p\).
Under the weak \(p\)-adic Schanuel conjecture, we prove the
pro-\(p\) version of this theorem when \(p=2\) or at least one of
the two number fields has a complex prime.

In earlier work, the author proved the pro-\(\Sigma\) version of the
Neukirch--Uchida theorem for any set \(\Sigma\) of rational primes of
positive upper Dirichlet density (see \cite[Theorem~7.1]{Shi} for a
more general result). It is natural to ask whether a single prime
suffices (cf.~\cite[Remark~7.15(i)]{Shi}).

For a number field \(K\), write \(G_K\) for its absolute Galois group,
\(K^{(p)}\) for its maximal pro-\(p\) Galois extension, and
\(G_K^{(p)}=G(K^{(p)}/K)\) for its Galois group.
The author initially obtained the following unconditional result,
where \(\mu_p\) denotes the group of \(p\)-th roots of unity.

\begin{introtheoremunconditional}
Let \(K_1,K_2\) be number fields. Suppose that \(\mu_p\subset K_1\).
Then every isomorphism of topological groups
\[
 G_{K_1}^{(p)}\xrightarrow{\sim}G_{K_2}^{(p)}
\]
is induced by a unique field isomorphism
\(\tau:K_2^{(p)}\xrightarrow{\sim}K_1^{(p)}\) with \(\tau(K_2)=K_1\).
In particular, no additional assumption on the number fields is
needed when \(p=2\).
\end{introtheoremunconditional}

The proof of this result is not included in the present version.
None of the arguments below depends on it. The unconditional proof
combines \cite[Proposition~5.8]{Shi} with a development of Takahashi's
method \cite{Tak} based on Waldschmidt's \(p\)-adic rank theorem
\cite[Th\'eor\`eme~2.1.p]{Wald}. The author intends to make the
original unconditional proof publicly available in due course.

While the author was preparing a manuscript presenting this proof,
OpenAI announced a proof of the weak \(p\)-adic Schanuel conjecture
(Conjecture~\ref{conj:schanuel}) in \cite[Theorem~1.1]{OAI1}.
See also \cite[Theorem~A]{OAI2} for the full conjecture.
Conjecture~\ref{conj:schanuel} yields a stronger rank estimate for the
matrices of \(p\)-adic logarithms used in the original proof.
Using this conjecture, we obtain a considerably
shorter proof and, for odd \(p\), can replace the assumption
\(\mu_p\subset K_1\) by the weaker assumption that at least one of
\(K_1,K_2\) has a complex prime.

We retain Conjecture~\ref{conj:schanuel} as an explicit hypothesis.
Our first main result is the following.

\begin{introtheoremA}
Assume Conjecture~\ref{conj:schanuel}. Let \(K_1,K_2\) be number fields.
Suppose that \(p=2\) or at least one of \(K_1,K_2\) has a complex prime.
Then every isomorphism of topological groups
\[
 G_{K_1}^{(p)}\xrightarrow{\sim}G_{K_2}^{(p)}
\]
is induced by a unique field isomorphism
\(\tau:K_2^{(p)}\xrightarrow{\sim}K_1^{(p)}\) with \(\tau(K_2)=K_1\).
\end{introtheoremA}

Under the assumptions of Theorem~A, extension of field isomorphisms
and conjugation give a canonical bijection
\[
 \Iso(K_2,K_1)\xrightarrow{\sim}
 \operatorname{OutIso}(G_{K_1}^{(p)},G_{K_2}^{(p)})
\]
(Corollary~\ref{cor:outer} for the full class of finite \(p\)-groups),
where \(\operatorname{OutIso}\) denotes the set of isomorphisms
modulo inner automorphisms of the target group.

We next use Theorem~A to extend the reconstruction result to a wider
class of Galois extensions of number fields.
We call a field \emph{\(p\)-closed} if it has no cyclic extension
of degree \(p\). In \cite[Corollary~7.3]{Shi}, the author considered
Galois extensions \(\Omega/K\) such that \(\Omega\) is \(\ell\)-closed
for every \(\ell\) in a set of primes of positive upper Dirichlet
density. Under the hypotheses of Theorem~B, it suffices to impose
this condition for a single prime \(p\).

\begin{introtheoremB}
Assume Conjecture~\ref{conj:schanuel}. For \(i=1,2\), let \(K_i\) be a
number field and \(\Omega_i/K_i\) a Galois extension such that
\(\Omega_i\) is \(p\)-closed. Suppose that at least one of
\(\Omega_1,\Omega_2\) has a complex prime. Then every isomorphism of
topological groups
\[
 G(\Omega_1/K_1)\xrightarrow{\sim}G(\Omega_2/K_2)
\]
is induced by a unique field isomorphism
\(\tau:\Omega_2\xrightarrow{\sim}\Omega_1\) with \(\tau(K_2)=K_1\).
\end{introtheoremB}

For \(p=2\), the hypothesis on complex primes is automatic, since
every \(2\)-closed field of characteristic zero contains \(\mu_4\).
For any \(p\), Theorem~B applies to the maximal pro-\(\mathcal C_i\)
extensions \(K_i^{\mathcal C_i}/K_i\) if each full class \(\mathcal C_i\)
contains \(\Z/p\Z\) and at least one of
\(K_1^{\mathcal C_1},K_2^{\mathcal C_2}\) has a complex prime
(Corollary~\ref{cor:fullclass}). Here a class of finite groups is
\emph{full} if it is closed under subgroups, quotients and extensions.
Thus each case of \cite[Conjecture~7.12]{Shi} follows from Theorem~B,
assuming Conjecture~\ref{conj:schanuel} for a suitable prime \(p\).

Since the maximal pro-\(2\) quotient of \(G_K\) can be recovered from
its maximal pronilpotent quotient, Theorem~A for \(p=2\) gives the
following consequence.

\begin{introcorollaryC}
Assume Conjecture~\ref{conj:schanuel} for \(p=2\). Then two number fields
are isomorphic if and only if the maximal pronilpotent quotients of
their absolute Galois groups are isomorphic as topological groups.
\end{introcorollaryC}

Theorem~A and Corollary~C respectively rule out the isomorphisms
of maximal pro-\(p\) and pronilpotent Galois groups conjectured
by Koymans and Pagano for nonisomorphic imaginary quadratic fields
(cf.~\cite[Conjectures~1.7 and~1.6]{KP} and Remark~\ref{rem:kp}).
In Corollary~C, group isomorphisms need not arise from field
isomorphisms (cf.~Remark~\ref{rem:nil-strong} and
Corollary~\ref{cor:nil-out}).

\medskip
\noindent\emph{Organization of the paper.}
In \S\ref{sec:local}, we characterize the decomposition groups at
finite primes \(v\) with \(\mu_p\subset K_v\) as the maximal closed
Demu\v{s}kin subgroups of \(G_K^{(p)}\). This yields a local
correspondence for any isomorphism
\(G_{K_1}^{(p)}\xrightarrow{\sim}G_{K_2}^{(p)}\).

In \S\ref{sec:cft}, we study \(\C_p\)-valued linear forms on the Galois
group of the compositum of all \(\Z_p\)-extensions of \(K\).
Using class field theory, we express their values at Frobenius elements
in terms of \(p\)-adic logarithms of algebraic numbers.

In \S\ref{sec:residue}, we address the main difficulty of recovering
residue characteristics away from \(p\). We use
Conjecture~\ref{conj:schanuel} to show that certain \(p\)-adic
logarithms of algebraic numbers are algebraically independent over
a field generated by other such logarithms
(Lemma~\ref{lem:log-independence}). Adapting an idea of
Takahashi~\cite{Tak}, we combine this result with the formulas of
\S\ref{sec:cft} to prove that, if at least one of \(K_1,K_2\) has
a complex prime, the local correspondence preserves residue
characteristics above a set of rational primes of positive density
(Proposition~\ref{prop:residue}).

In \S\ref{sec:main}, we apply \cite[Proposition~7.7]{Shi} to
construct the field isomorphism in Theorem~A from the local data
recovered in \S\S\ref{sec:local}--\ref{sec:residue}.
The proof of this proposition builds on the methods developed
in \cite{Iv2,Shi1,Shi2} for Galois groups with restricted ramification.
Finally, we deduce Theorem~B and Corollary~C from Theorem~A.

\addtocontents{toc}{\protect\setcounter{tocdepth}{0}}
\section*{Acknowledgements}
The author would like to thank Professors Yuichiro Taguchi and
Manabu Ozaki for drawing his attention to Takahashi's paper~\cite{Tak}.
The author is also grateful to Naganori Yamaguchi and Shun Ishii
for encouraging him to make these results public promptly.
This work was supported by JSPS KAKENHI Grant Number~JP25KJ0125.

\section*{Notation}
Throughout this paper, we fix a prime number \(p\) and an algebraic
closure \(\overline{\Q}\) of \(\Q\). Unless otherwise specified, all
algebraic extensions of \(\Q\) are regarded as subfields of
\(\overline{\Q}\).

Let \(K\) be a field. For a Galois extension \(L/K\), write
\(G(L/K)\) for its Galois group. Fix a separable closure
\(\overline K\) of \(K\) and put \mbox{\(G_K=G(\overline K/K)\)}.
We write \(K^{(p)}\) for the maximal pro-\(p\) Galois extension of \(K\),
and set
\(G_K^{(p)}=G(K^{(p)}/K)\).
For a profinite group \(G\), we write \(G^{(p)}\) for its maximal
pro-\(p\) quotient.
A field \(K\) is said to be \emph{\(p\)-closed}
if it has no cyclic extension of degree \(p\), or equivalently if
\(K^{(p)}=K\).

For \(n\in\Z_{>0}\), we write \(\mu_n\)
for the group of \(n\)-th roots of unity in \(\overline{\Q}\) (or in an
algebraic closure of a local field when working locally).
For an algebraic extension \(K/\Q\), let \(P_K\) denote its set of places,
\(P_{K,f}\) its set of finite primes, and \(P_{K,q}\) the subset of
primes above a rational prime \(q\). For a number field \(K\), we write \(r_1(K)\) and
\(r_2(K)\) for the numbers of real and complex primes of \(K\), respectively.
For an algebraic extension \(L/K\) and
\(S\subset P_K\), we write \(S(L)\) for the set of places of \(L\)
lying above places in \(S\).
For a place \(w\) of a Galois extension \(L/K\),
write \(D_w(L/K)\) for the decomposition group at \(w\) in \(G(L/K)\). The
decomposition group at a place of \(K\) in \(G(L/K)\) is defined up to conjugation.
For a finite Galois extension \(F/\Q\), write \(\cs(F/\Q)\) for the set
of rational primes that split completely in \(F\). Let \(\C_p\) be the completion of an
algebraic closure of \(\Q_p\).

Given field extensions \(\Omega_i/K_i\) (\(i=1,2\)), we write
\(\Iso(\Omega_2/K_2,\Omega_1/K_1)\) for the set of field isomorphisms
\(\tau:\Omega_2\to\Omega_1\) with \(\tau(K_2)=K_1\).
All homomorphisms between profinite groups are understood to be
continuous. For profinite groups \(G_1,G_2\), we write \(\Iso(G_1,G_2)\)
for the set of topological group isomorphisms from \(G_1\) to
\(G_2\), and \(\operatorname{OutIso}(G_1,G_2)\) for its quotient
by inner automorphisms of \(G_2\). We put
\(\operatorname{Out}(G)=\operatorname{OutIso}(G,G)\).

\addtocontents{toc}{\protect\setcounter{tocdepth}{1}}
\section{Decomposition groups and the local correspondence}\label{sec:local}

Let \(K\) be a number field. For \(\widetilde{v}\in P_{K^{(p)}}\), put \(D_{\widetilde{v}}=D_{\widetilde{v}}(K^{(p)}/K)\).
In this section, we recover \(D_{\widetilde v}\) whenever
\(v=\widetilde v|_K\in P_{K,f}\) and \(\mu_p\subset K_v\).
For an earlier result on the number and local degrees of primes
above \(p\) in totally imaginary number fields containing \(\mu_p\),
see Hironaka-Kobayashi~\cite[Theorem~14]{HK}.

\subsection{Maximal Demu\v{s}kin subgroups}

We use the cohomology of profinite groups
(cf.~\cite[I \S2]{NSW}). For a profinite group \(H\), we write
\[
 H^j(H)=H^j(H,\F_p),\qquad
 d(H)=\dim_{\F_p}H^1(H),
\]
where \(H\) acts trivially on \(\F_p\).
By a Demu\v{s}kin group we mean a finitely generated pro-\(p\) Poincar\'e duality group of dimension two (cf.~\cite[(3.7.6), (3.9.9)]{NSW}). Note that, unlike in \cite{NSW}, we do not regard \(\Z/2\Z\) as a Demu\v{s}kin group.

In the following, we use the facts that \(K^{(p)}\) is
\(p\)-closed and that, if \(\Omega/K\) is Galois and \(\Omega\) is \(p\)-closed,
then for every finite subextension \(L\) of \(\Omega/K\),
\begin{equation}\label{eq:open-prop}
               G(\Omega/L)^{(p)} \xrightarrow{\sim} G_L^{(p)}
\end{equation}
by restriction.

\begin{lemma}\label{lem:dec-basic}
The following hold.
\begin{enumerate}
\item[(i)]
For every \(\widetilde{v}\in P_{K^{(p)},f}\), the canonical
surjection
\[
    G_{K_v}^{(p)}\longrightarrow D_{\widetilde{v}},
\]
where \(v=\widetilde{v}|_K\), is an isomorphism.

\item[(ii)]
For any distinct \(\widetilde{v},\widetilde{w}
\in P_{K^{(p)},f}\), we have
\[
    D_{\widetilde{v}}\cap D_{\widetilde{w}}=\{1\}.
\]
\end{enumerate}
\end{lemma}

\begin{proof}
These assertions follow from
\cite[Propositions~1.2, 1.4]{Shi}, respectively.
\end{proof}

\begin{lemma}\label{lem:local-inj}
Let \(H\) be a closed subgroup of \(G_K^{(p)}\) and let
\(M=(K^{(p)})^H\). For each \(w\in P_M\), choose a prolongation
\(\widetilde{w}\in P_{K^{(p)}}\). Then the restriction maps give an injection
\[
          H^2(H)\ \lhook\joinrel\longrightarrow\
             \prod_{w\in P_M} H^2(H\cap D_{\widetilde{w}}).
\]
\end{lemma}

\begin{proof}
The assertion is essentially contained in the proof of
\cite[Proposition~2.10]{Shi}.
For the reader's convenience, we give a proof here.

For each finite subextension \(L\) of \(M/K\) and each
\(v\in P_L\), choose a prolongation \(\widetilde v\in P_{K^{(p)}}\),
using conjugation to compare different choices of
prolongation in the restriction maps. By \cite[Lemma~2.7]{Shi},
taking the direct limit over all such \(L\), we obtain
an injection
\[
    H^2(H)
    \simeq
    \varinjlim_L H^2(G(K^{(p)}/L))
    \hookrightarrow
    \varinjlim_L
    \bigoplus_{v\in P_L}
    H^2(D_{\widetilde{v}}(K^{(p)}/L)).
\]
For finite subextensions \(L\subset L'\) of \(M/K\), the restriction
map \(P_{L'}\to P_L\) has finite fibers.
For each \(w\in P_M\), we have
\[
    \varinjlim_L H^2(D_{\widetilde w}(K^{(p)}/L))
    \simeq H^2(H\cap D_{\widetilde w}).
\]
Thus, by \cite[Lemma~2.13]{Iv1}, the natural map
\[
    \varinjlim_L
    \bigoplus_{v\in P_L}
    H^2(D_{\widetilde{v}}(K^{(p)}/L))
    \longrightarrow
    \prod_{w\in P_M} H^2(H\cap D_{\widetilde{w}})
\]
is injective. This completes the proof.
\end{proof}

\begin{proposition}\label{prop:dem-loc}
The set of maximal closed Demu\v{s}kin
subgroups of \(G_K^{(p)}\) is
\[
 \{D_{\widetilde{v}}\mid
   \widetilde{v}\in P_{K^{(p)},f},\ \mu_p\subset K_{\widetilde v|_K}\}.
\]
Each such subgroup determines \(\widetilde{v}\) uniquely. Writing
\(v=\widetilde v|_K\), we have
\[
 d(D_{\widetilde{v}})=
 \begin{cases}
 [K_v:\Q_p]+2 &\text{if }v\mid p,\\
 2 &\text{if }v\nmid p.
 \end{cases}
\]
\end{proposition}

\begin{proof}
Let \(H\) be a closed Demu\v{s}kin subgroup of
\(G_K^{(p)}\). First, we show that, for any closed subgroup \(J\subsetneq H\),
the restriction map
\[
    \operatorname{res}: H^2(H)\longrightarrow H^2(J)
\]
is zero.
Let \(V\) be an open subgroup of \(H\) such that
\(J\subset V\subsetneq H\). Since \(H\) and \(V\) are Poincar\'e duality
groups of dimension two, we have
\[
    H^2(H)\simeq H^2(V)\simeq \F_p.
\]
Moreover, the corestriction map
\[
    \operatorname{cor}: H^2(V)\longrightarrow H^2(H)
\]
is surjective, hence an isomorphism
(cf.~\cite[(3.3.11), III \S7]{NSW}).
Since
\[
    \operatorname{cor}\circ\operatorname{res}
    = [H:V]\cdot\operatorname{id}_{H^2(H)}=0,
\]
the restriction map
\[
    H^2(H)\longrightarrow H^2(V)
\]
is zero. Thus, the restriction map
\(H^2(H)\longrightarrow H^2(J)\) is also zero.

On the other hand, since \(H^2(H)\simeq\F_p\),
Lemma~\ref{lem:local-inj} implies that there exists
\(\widetilde{v}\in P_{K^{(p)}}\) such that
the restriction map
\[
    H^2(H)\longrightarrow
    H^2(H\cap D_{\widetilde{v}})
\]
is nonzero. It follows from the above argument that
\[
    H\subset D_{\widetilde{v}}.
\]
Since \(H\) is infinite, \(\widetilde{v}\in P_{K^{(p)},f}\).
Write \(v=\widetilde{v}|_K\). By
Lemma~\ref{lem:dec-basic}\textup{(i)}, we have
\[
    G_{K_v}^{(p)}\xrightarrow{\sim} D_{\widetilde{v}}.
\]
By Lemma~\ref{lem:dec-basic}\textup{(ii)},
\(\widetilde{v}\) is uniquely determined by \(H\).

By \cite[(7.5.9), (7.5.11)]{NSW}, if
\(\mu_p\subset K_v\), then \(D_{\widetilde{v}}\) is
a Demu\v{s}kin group of the rank stated in the
proposition. Otherwise, \(D_{\widetilde{v}}\) is
a free pro-\(p\) group, so
\[
    \operatorname{cd}_p(H)
    \leq \operatorname{cd}_p(D_{\widetilde{v}})
    \leq 1,
\]
which contradicts the fact that \(H\) is a
Demu\v{s}kin group.

Thus, every closed Demu\v{s}kin subgroup of
\(G_K^{(p)}\) is contained in a unique decomposition
group \(D_{\widetilde{v}}\) with
\(\widetilde{v}\in P_{K^{(p)},f}\) and \(\mu_p\subset K_v\).
Conversely, each such decomposition group is itself
a Demu\v{s}kin group. The maximality of these
decomposition groups among the closed Demu\v{s}kin
subgroups follows from Lemma~\ref{lem:dec-basic}\textup{(ii)}.
This completes the proof.
\end{proof}

\subsection{The local correspondence}

Let \(K_1,K_2\) be number fields, and let
\[
 \sigma:G_{K_1}^{(p)}\xrightarrow{\sim}G_{K_2}^{(p)}
\]
be an isomorphism. Following \cite[Definition~3.1]{Shi}, for subsets
\(S_i\subset P_{K_i,f}\), we call a bijection
\[
 \phi:S_1(K_1^{(p)})\xrightarrow{\sim}S_2(K_2^{(p)})
\]
a \emph{local correspondence} between \(S_1\) and \(S_2\) for
\(\sigma\) if
\[
 \sigma(D_{\widetilde v})=D_{\phi(\widetilde v)}
 \qquad(\widetilde v\in S_1(K_1^{(p)})).
\]
We call \(\phi\) \emph{Galois equivariant} if
\(\phi(g\widetilde v)=\sigma(g)\phi(\widetilde v)\) for all
\(g\in G_{K_1}^{(p)}\) and \(\widetilde v\in S_1(K_1^{(p)})\).
Conditions \textup{(Char)} and \textup{(Deg)} of
\cite[Definition~3.1]{Shi} mean that corresponding primes of the
base fields have the same residue characteristic and the same
absolute local degree, respectively.

\begin{proposition}\label{prop:local-correspondence}
For \(i=1,2\), put
\[
 S_i=\{v\in P_{K_i,f}\mid \mu_p\subset (K_i)_v\}.
\]
Then there exists a unique local correspondence \(\phi\) between
\(S_1\) and \(S_2\) for \(\sigma\). Moreover, \(\phi\) is Galois
equivariant and restricts to a local correspondence between
\(S_1\cap P_{K_1,p}\) and \(S_2\cap P_{K_2,p}\) satisfying conditions
\textup{(Char)} and \textup{(Deg)}.
\end{proposition}

\begin{proof}
For \(i=1,2\), let \(\mathcal D_{i,\max}\) be the set of maximal
closed Demu\v{s}kin subgroups of \(G_{K_i}^{(p)}\). By
Proposition~\ref{prop:dem-loc}, we obtain the commutative diagram
\[
 \begin{array}{ccc}
 S_1(K_1^{(p)})&\xrightarrow{\sim}&\mathcal D_{1,\max}\\
 \Big\downarrow{\scriptstyle\phi}&&
 \Big\downarrow{\scriptstyle D\mapsto\sigma(D)}\\
 S_2(K_2^{(p)})&\xrightarrow{\sim}&\mathcal D_{2,\max}.
 \end{array}
\]
The horizontal bijections send primes to their decomposition groups
and are Galois equivariant. This defines \(\phi\) uniquely and gives
its Galois equivariance.
By Proposition~\ref{prop:dem-loc}, the primes
\(\widetilde v\in S_i(K_i^{(p)})\) above \(p\) are characterized by
the inequality \(d(D_{\widetilde v})>2\). For corresponding
primes \(\widetilde v_i\) above \(v_i\in S_i\cap P_{K_i,p}\), we have
\[
 [(K_1)_{v_1}:\Q_p]=d(D_{\widetilde v_1})-2
 =d(D_{\widetilde v_2})-2=[(K_2)_{v_2}:\Q_p].
\]
Hence the restricted correspondence satisfies \textup{(Char)} and
\textup{(Deg)}.
\end{proof}

The following corollary will not be used in the proofs of the main results.

\begin{corollary}\label{cor:root-detection}
We have \(\mu_p\subset K_1\) if and only if \(\mu_p\subset K_2\).
Let \(S_1,S_2\) and \(\phi\) be as in Proposition~\ref{prop:local-correspondence}.
If these equivalent conditions hold, then \(\phi\) is a local
correspondence between \(P_{K_1,f}\) and \(P_{K_2,f}\),~and
\[
 [K_1:\Q]=[K_2:\Q].
\]
\end{corollary}

\begin{proof}
For \(p=2\), the equivalence is automatic. Suppose that \(p\) is odd.
For \(i=1,2\) and each \(v\in S_i\), choose a prolongation
\(\widetilde v\) to \(K_i^{(p)}\), making the choices compatible
with \(\phi\). By the inflation isomorphisms of
\cite[(7.5.8), (10.4.8)]{NSW}, Lemma~\ref{lem:dec-basic}\textup{(i)},
and Poitou--Tate duality (cf.~\cite[(8.6.10)]{NSW}), we have an exact
sequence
\[
 H^2(G_{K_i}^{(p)})
 \xrightarrow{\operatorname{res}}
 \bigoplus_{v\in S_i}H^2(D_{\widetilde v})
 \longrightarrow H^0(G_{K_i},\mu_p)^\vee
 \longrightarrow 0,
\]
where \(\vee\) denotes Pontryagin duality. The local terms at finite
primes outside \(S_i\) vanish by local duality
(cf.~\cite[(7.2.6)]{NSW}), and those at archimedean places vanish
since \(p\) is odd.
By Proposition~\ref{prop:local-correspondence}, \(\sigma\) identifies
the two restriction maps. Since the restriction map is surjective
if and only if \(\mu_p\not\subset K_i\), the equivalence follows.

For any \(p\), if \(\mu_p\subset K_i\) for \(i=1,2\), then
\(S_i=P_{K_i,f}\).
Thus, by Proposition~\ref{prop:local-correspondence}, we have
\[
 [K_1:\Q]
 =\sum_{v_1\mid p}[(K_1)_{v_1}:\Q_p]
 =\sum_{v_2\mid p}[(K_2)_{v_2}:\Q_p]
 =[K_2:\Q]. \qedhere
\]
\end{proof}

\section{Maximal multiple \texorpdfstring{$\Z_p$}{Zp}-extensions}\label{sec:cft}

For a number field \(K\), write \(K^{(\infty)}=K^{(\infty,p)}\)
for the compositum of all \(\Z_p\)-extensions of \(K\), and put
\(\Gamma_K=\Gamma_{K,p}=G(K^{(\infty)}/K)\), written additively.
For every Galois extension \(\Omega/K\) with \(\Omega\) \(p\)-closed,
the group \(G(\Omega/K)\) has the characteristic quotient
\begin{equation}\label{eq:canonical-gamma}
 \Gamma_K=G(\Omega/K)\Big/
 \bigcap_{\eta\in\Hom_{\mathrm{cts}}(G(\Omega/K),\Z_p)}\ker\eta.
\end{equation}
The group \(\Gamma_K\) is a free \(\Z_p\)-module of finite rank,
and we have
\[
 \operatorname{rank}_{\Z_p}\Gamma_K\geq r_2(K)+1
\]
(cf.~\cite[(10.3.20)(ii)]{NSW}).%
\footnote{OpenAI has recently announced a proof of Leopoldt's
conjecture, which asserts that equality holds here
(see \cite[Theorem~1.2(i)]{OAI1}).
Our argument requires only the lower bound.}

\subsection{Local reciprocity and linear forms}\label{subsec:linear-forms}

For a multiplicative abelian group \(B\) whose quotients
\(B/B^{p^a}\) are finite for all \(a\in\Z_{>0}\), write
\(\widehat B=\varprojlim_{a\ge1}B/B^{p^a}\) for its pro-\(p\)
completion. Let \(A_K=G_{K,P_{K,p}}^{(p),\mathrm{ab}}\) denote the Galois group
of the maximal abelian pro-\(p\) extension of \(K\) unramified at all
\(v\in P_{K,f}\smallsetminus P_{K,p}\) and split completely at the real primes.
For each \(v\mid p\), write
\[
 \operatorname{rec}_v:\widehat{K_v^\times}\longrightarrow A_K
\]
for the homomorphism induced by local reciprocity. We write \(A_K\)
additively and normalize the reciprocity maps to send uniformizers
to arithmetic Frobenius elements in unramified quotients.
We use the same symbol for the restriction of \(\operatorname{rec}_v\)
to \(\widehat{\mathcal O_{K_v}^\times}\).
For a finite abelian group \(B\), write \(B(p)\) for its
\(p\)-primary part.

\begin{lemma}\label{lem:cft}
We have an exact sequence
\begin{equation}\label{eq:class-units}
 \widehat{\mathcal O_K^\times}
 \xrightarrow{\operatorname{loc}_p}
 \prod_{v\mid p}\widehat{\mathcal O_{K_v}^\times}
 \xrightarrow{\sum_{v\mid p}\operatorname{rec}_v}A_K
 \longrightarrow\Cl(\mathcal O_K)(p)\longrightarrow0,
\end{equation}
where \(\operatorname{loc}_p\) is induced by diagonal localization.
Moreover, \(A_K\) is a finitely generated \(\Z_p\)-module, and
\begin{equation}\label{eq:tors-quotient}
 \Gamma_K=A_K/(A_K)_{\mathrm{tors}}.
\end{equation}
\end{lemma}

\begin{proof}
The upper row of \cite[(10.3.13)]{NSW} with \(S=S_p\cup S_\infty\)
and \(T=\varnothing\) gives the exact sequence
\[
 \widehat{\mathcal O_K^\times}
 \longrightarrow
 \Bigl(\prod_{v\mid p}\widehat{\mathcal O_{K_v}^\times}\Bigr)
 \times U_\infty
 \xrightarrow{\rho}G_S^{(p),\mathrm{ab}}
 \longrightarrow\Cl(\mathcal O_K)(p)\longrightarrow0,
\]
where
\[
 U_\infty=\prod_{v\mid\infty}\widehat{K_v^\times}
 \simeq
 \begin{cases}
  (\Z/2\Z)^{r_1(K)} & \text{if }p=2,\\
  0 & \text{if }p\ne 2.
 \end{cases}
\]
By local reciprocity, \(\rho(U_\infty)\) is generated by the
decomposition groups at the real primes. Hence
\[
 G_S^{(p),\mathrm{ab}}/\rho(U_\infty)=A_K.
\]
Taking the quotients by \(U_\infty\) and \(\rho(U_\infty)\)
gives \eqref{eq:class-units}.

By \eqref{eq:class-units}, \(A_K\) is a finitely generated
\(\Z_p\)-module. Every \(\Z_p\)-extension of \(K\) is unramified
at finite primes not dividing \(p\) (cf.~\cite[(10.3.20)(ii)]{NSW})
and split completely at the real primes. Thus every continuous
homomorphism \(G_K\to\Z_p\) factors through \(A_K\).
Since \(A_K\) is finitely generated over \(\Z_p\), we have
\[
 \bigcap_{\eta\in\Hom_{\mathrm{cts}}(A_K,\Z_p)}\ker\eta
 =(A_K)_{\mathrm{tors}}.
\]
Hence \eqref{eq:tors-quotient} follows from \eqref{eq:canonical-gamma}.
\end{proof}

For each \(v\mid p\), we also write \(\operatorname{rec}_v\) for
the composite
\[
 \widehat{K_v^\times}\xrightarrow{\operatorname{rec}_v}A_K
 \longrightarrow\Gamma_K.
\]
Its image is the decomposition group at \(v\) in \(\Gamma_K\).

\begin{lemma}\label{lem:rational-units}
We have an exact sequence of \(\Q_p\)-vector spaces
\[
 \widehat{\mathcal O_K^\times}\otimes_{\Z_p}\Q_p
 \xrightarrow{\operatorname{loc}_p}
 \prod_{v\mid p}(\widehat{\mathcal O_{K_v}^\times}\otimes_{\Z_p}\Q_p)
 \xrightarrow{\sum_{v\mid p}\operatorname{rec}_v}
 \Gamma_K\otimes_{\Z_p}\Q_p\longrightarrow0.
\]
\end{lemma}

\begin{proof}
Since \(\Cl(\mathcal O_K)(p)\) is finite, the assertion follows by
tensoring \eqref{eq:class-units} with \(\Q_p\) over \(\Z_p\) and using
\eqref{eq:tors-quotient}.
\end{proof}

Let \(\log_p:\C_p^\times\to\C_p\) be the \(p\)-adic logarithm
normalized by \(\log_p(p)=0\). For a finite extension \(\kappa/\Q_p\),
the logarithm on \(\mathcal O_\kappa^\times\) has finite kernel and
its image is a full \(\Z_p\)-lattice in \(\kappa\). It therefore
induces a \(\Q_p\)-linear isomorphism
\[
 \widehat{\mathcal O_\kappa^\times}\otimes_{\Z_p}\Q_p
 \xrightarrow[\sim]{\log_p}\kappa.
\]

Write
\[
 V_K=\Hom_{\mathrm{cts}}(\Gamma_K,\C_p),
\]
regarded as a \(\C_p\)-vector space (the target is additive).
Its elements are \(\Z_p\)-linear by continuity. We call them
\(\C_p\)-valued linear forms on \(\Gamma_K\). Note that
\[
 \dim_{\C_p}V_K=\operatorname{rank}_{\Z_p}\Gamma_K
 \ge r_2(K)+1.
\]

\begin{lemma}\label{lemma:descent}
For each \(\psi\in V_K\), there exists a unique \(\Q_p\)-linear map
\[
 f_\psi:\prod_{v\mid p}K_v\longrightarrow\C_p
\]
such that
\[
 f_\psi((\log_p u_v)_{v\mid p})
 =\sum_{v\mid p}\psi(\operatorname{rec}_v(u_v))
\]
for every \((u_v)_{v\mid p}\in\prod_{v\mid p}\mathcal O_{K_v}^\times\).
Moreover, we have a \(\C_p\)-linear isomorphism
\[
 \begin{aligned}
 V_K&\xrightarrow{\sim}
 \left\{f\in\Hom_{\Q_p}\Bigl(\prod_{v\mid p}K_v,\C_p\Bigr)
 \;\middle|\;
 \begin{gathered}
 f((\log_p\varepsilon)_{v\mid p})=0\\
 (\varepsilon\in\mathcal O_K^\times)
 \end{gathered}
 \right\},\\
 \psi&\longmapsto f_\psi.
 \end{aligned}
\]
\end{lemma}

\begin{proof}
Since \(\Gamma_K\) is a free \(\Z_p\)-module of finite rank,
restriction to \(\Gamma_K\) induces a \(\C_p\)-linear isomorphism
\[
 \Hom_{\Q_p}(\Gamma_K\otimes_{\Z_p}\Q_p,\C_p)
 \xrightarrow{\sim}V_K.
\]
Applying \(\Hom_{\Q_p}(-,\C_p)\) to the exact sequence of
Lemma~\ref{lem:rational-units} and using the isomorphisms
\[
 \widehat{\mathcal O_{K_v}^\times}\otimes_{\Z_p}\Q_p
 \xrightarrow[\sim]{\log_p}K_v
 \qquad(v\mid p),
\]
we obtain the assertion.
\end{proof}

Put \(d=[K:\Q]\), and let \(\tau_1,\ldots,\tau_d:K\hookrightarrow\C_p\)
be the distinct embeddings. We also write \(\tau_j\) for its
\(\Q_p\)-linear extension
\[
 K\otimes_{\Q}\Q_p\simeq\prod_{v\mid p}K_v
 \longrightarrow\C_p,\qquad
 a\otimes b\longmapsto\tau_j(a)b.
\]
The \(\C_p\)-algebra isomorphism
\[
 K\otimes_{\Q}\C_p\xrightarrow{\sim}\C_p^d,\qquad
 a\otimes b\longmapsto(\tau_j(a)b)_{1\le j\le d},
\]
shows that \(\tau_1,\ldots,\tau_d\) form a \(\C_p\)-basis of
\(\Hom_{\Q_p}(\prod_{v\mid p}K_v,\C_p)\).
For \(\psi\in V_K\), write
\[
 f_\psi=\sum_{j=1}^d c_j\tau_j,
 \qquad c_j\in\C_p.
\]
We call \(c_1,\ldots,c_d\) the \emph{coefficients} of
\(\psi\) with respect to \(\tau_1,\ldots,\tau_d\).

\begin{lemma}\label{lem:coefficients}
The following hold.
\begin{enumerate}
\item[(i)]
We have a \(\C_p\)-linear isomorphism
\begin{equation}\label{eq:ann-units}
 \begin{aligned}
 V_K&\xrightarrow{\sim}
 \left\{(c_1,\ldots,c_d)\in\C_p^d
 \;\middle|\;
 \begin{gathered}
 \sum_{j=1}^d c_j\log_p\tau_j(\varepsilon)=0\\
 (\varepsilon\in\mathcal O_K^\times)
 \end{gathered}
 \right\},\\
 \psi&\longmapsto(c_1,\ldots,c_d).
 \end{aligned}
\end{equation}

\item[(ii)]
Let \(\psi\in V_K\) have coefficients \(c_1,\ldots,c_d\).
For every \(a\in K^\times\) with \(\operatorname{ord}_v(a)=0\)
for all \(v\mid p\), we have
\begin{equation}\label{eq:unit-log-form}
 \sum_{v\mid p}\psi(\operatorname{rec}_v(a))
 =f_\psi((\log_p a)_{v\mid p})
 =\sum_{j=1}^d c_j\log_p\tau_j(a).
\end{equation}
\end{enumerate}
\end{lemma}

\begin{proof}
For \(a\) as in \textup{(ii)}, we have
\[
 \tau_j((\log_p a)_{v\mid p})=\log_p\tau_j(a)
 \qquad(1\le j\le d),
\]
since the \(p\)-adic logarithm commutes with the \(\Q_p\)-embeddings
\(K_v\hookrightarrow\C_p\) for \(v\mid p\).
Applying this identity to global units gives \textup{(i)} by
Lemma~\ref{lemma:descent}. For \(\psi\in V_K\), the defining property
of \(f_\psi\) gives the first equality in \eqref{eq:unit-log-form},
and the identity above gives the second.
\end{proof}

\subsection{Values at Frobenius elements}\label{subsec:frob-values}

Put \(p^*=p\) for odd \(p\) and \(p^*=4\) for \(p=2\).
Write \(\mu_{p^\infty}=\bigcup_{n\geq1}\mu_{p^n}\).
For a number field \(K\), denote by \(w_{K,p}\) the composite
\[
 G_K\longrightarrow\operatorname{Aut}(\mu_{p^\infty})
 \simeq\Z_p^\times\longrightarrow 1+p^*\Z_p,
\]
where the first map is induced by the natural action of \(G_K\)
on \(\mu_{p^\infty}\) and the last map is the projection with
kernel \((\Z_p^\times)_{\mathrm{tors}}\).
Since \(1+p^*\Z_p\) is isomorphic to \(\Z_p\) as a topological group,
\(w_{K,p}\) factors through \(G_K^{(p)}\) and \(\Gamma_K\).
We also write \(w_{K,p}\) for the induced characters
\[
    G_K^{(p)}\longrightarrow 1+p^*\Z_p,
    \qquad
    \Gamma_K\longrightarrow 1+p^*\Z_p.
\]
By \cite[Proposition~3.5]{Shi} (see also
\cite[Proposition~2.16]{Shi}), \(w_{K,p}\) can be recovered
group-theoretically from \(G_K^{(p)}\). Note that
\(\log_p\circ w_{K,p}\in V_K\).
For \(v\in P_{K,f}\), write \(\mathrm{N}v\) for the cardinality of
its residue field. For \(v\nmid p\), write
\(\gamma_v\in\Gamma_K\) for the arithmetic Frobenius element at \(v\).
We have
\begin{equation}\label{eq:main-cyclo}
 \log_p w_{K,p}(\gamma_v)=\log_p\mathrm{N}v\ne0.
\end{equation}
Indeed, \(\mathrm{N}v\) is a \(p\)-adic unit and, as a rational
integer greater than one, cannot be a root of unity.
In particular, the decomposition group at \(v\) in \(\Gamma_K\)
is \(\Z_p\gamma_v\simeq\Z_p\).

\begin{lemma}\label{lemma:frob}
Let \(v\in P_{K,f}\smallsetminus P_{K,p}\), and let \(a\in K^\times\)
be such that \((a)=v^s\) for some \(s\in\Z_{>0}\). Then
\begin{equation}\label{eq:principal}
 \sum_{w\mid p}\operatorname{rec}_w(a)=-s\gamma_v.
\end{equation}
For \(\psi\in V_K\) with coefficients
\(c_1,\ldots,c_d\), we have
\begin{equation}\label{eq:frob-values}
 \begin{aligned}
 -s\psi(\gamma_v)&=\sum_{j=1}^d c_j\log_p\tau_j(a),\\
 s\log_p\mathrm{N}v&=\sum_{j=1}^d\log_p\tau_j(a).
 \end{aligned}
\end{equation}
\end{lemma}

\begin{proof}
By global reciprocity, the image of the principal id\`ele defined by
\(a\) is trivial. Since \(K^{(\infty)}/K\) is unramified at all finite
primes away from \(p\) and split completely at all real primes, we obtain
\[
 0=\sum_{w\mid p}\operatorname{rec}_w(a)
   +\sum_{w\in P_{K,f}\smallsetminus P_{K,p}}
                    \operatorname{ord}_w(a)\gamma_w
 =\sum_{w\mid p}\operatorname{rec}_w(a)+s\gamma_v.
\]
The first equality of \eqref{eq:frob-values} follows from
\eqref{eq:principal} and \eqref{eq:unit-log-form}, since \(a\) is a
unit at all primes above \(p\). The second follows from
\(N_{K/\Q}(a)=\pm(\mathrm{N}v)^s\).
\end{proof}

\section{Recovering the residue characteristics}\label{sec:residue}

Our approach to recovering the residue characteristics is inspired by
the method of Takahashi \cite[\S\S4.2, 4.4--4.5]{Tak}, which uses
\(p\)-adic logarithms to compare the images of primes under reciprocity maps.
Here we use the following form of the weak \(p\)-adic Schanuel conjecture
(cf.~\cite[Conjecture~3.10]{CM}). Fix an embedding
\(\iota:\overline{\Q}\hookrightarrow\C_p\).

\begin{conjecture}\label{conj:schanuel}
Let \(a_1,\ldots,a_m\in\overline{\Q}^{\times}\). If
\(\log_p\iota(a_1),\ldots,\log_p\iota(a_m)\) are linearly independent
over \(\Q\), then they are algebraically independent over \(\Q\).
\end{conjecture}

A proof of Conjecture~\ref{conj:schanuel} has recently been announced by
OpenAI in \cite[Theorem~1.1]{OAI1}. See also \cite[Theorem~A]{OAI2}
for the full \(p\)-adic Schanuel conjecture. In this paper we retain
Conjecture~\ref{conj:schanuel} as an explicit hypothesis.

\subsection{Algebraic independence of \texorpdfstring{$p$}{p}-adic logarithms}

For a number field \(F\) and \(a\in F^\times\), the support of \(a\)
in \(F\) is the set \(\{w\in P_{F,f}\mid \operatorname{ord}_w(a)\ne0\}\).

\begin{lemma}\label{lem:log-independence}
Assume Conjecture~\ref{conj:schanuel}. Let \(F\) be a number field,
let \(m\in\Z_{>0}\), \(n\in\Z_{\ge0}\), and let
\(a_1,\ldots,a_m,b_1,\ldots,b_n\in F^\times\) be units at the prime
of \(F\) induced by \(\iota\). Put
\[
 E=\Q(\log_p\iota(b_1),\ldots,\log_p\iota(b_n)).
\]
Suppose that, for each \(1\le i\le m\), there exists \(w_i\in P_{F,f}\)
such that
\[
 \operatorname{ord}_{w_i}(a_i)\ne0,\qquad
 \operatorname{ord}_{w_i}(a_j)=0\ (j\ne i),\qquad
 \operatorname{ord}_{w_i}(b_k)=0\ (1\le k\le n).
\]
Then \(\log_p\iota(a_1),\ldots,\log_p\iota(a_m)\) are algebraically
independent over \(E\).
\end{lemma}

\begin{proof}
Suppose that \(s_i,t_k\in\Z\) satisfy
\[
 \sum_{i=1}^m s_i\log_p\iota(a_i)
 +\sum_{k=1}^n t_k\log_p\iota(b_k)=0.
\]
The element \(\prod_i a_i^{s_i}\prod_k b_k^{t_k}\) is a unit at the
prime induced by \(\iota\), so the vanishing of its logarithm implies
that it is a root of unity. Taking valuations at \(w_i\), we obtain
\[
 0=s_i\operatorname{ord}_{w_i}(a_i),
\]
whence \(s_i=0\) for every \(i\).

Let \(B\) be a maximal \(\Q\)-linearly independent subset of
\[
 \{\log_p\iota(b_1),\ldots,\log_p\iota(b_n)\}.
\]
Then \(E=\Q(B)\). By the above argument,
\[
 \log_p\iota(a_1),\ldots,\log_p\iota(a_m)
\]
together with the elements of \(B\) are linearly independent over
\(\Q\), hence algebraically independent over \(\Q\) by
Conjecture~\ref{conj:schanuel}. This proves the assertion.
\end{proof}

\begin{lemma}\label{lem:degree-one-supports}
Let \(F/\Q\) be a finite Galois extension, \(K\subset F\) a number
field, and \(q\) a rational prime. Let \(v\in P_{K,q}\) with
\([K_v:\Q_q]=1\), and let \(a\in K^\times\) and \(s\in\Z_{>0}\) satisfy
\((a)=v^s\).
Then the elements \(\tau(a)\) for the distinct embeddings
\(\tau:K\hookrightarrow F\) have nonempty, pairwise disjoint supports
in \(F\), all contained in \(P_{F,q}\).
\end{lemma}

\begin{proof}
Since \((a)=v^s\), the support of \(\tau(a)\) consists of the primes
of \(F\) above \(\tau(v)\). For each \(w\in P_{F,q}\), at most one
embedding \(\tau:K\hookrightarrow F\) satisfies \(w\mid\tau(v)\),
since any such \(\tau\) extends to the unique \(\Q_q\)-embedding
\(K_v=\Q_q\hookrightarrow F_w\).
\end{proof}

\subsection{The local correspondence and residue characteristics}

Let \(K_1,K_2\) be number fields, and let
\[
 \sigma:G_{K_1}^{(p)}\xrightarrow{\sim}G_{K_2}^{(p)}
\]
be an isomorphism. For \(i=1,2\), put
\[
 S_i=\{v\in P_{K_i,f}\mid \mu_p\subset (K_i)_v\},
\]
and write \(\phi\) for the local correspondence between \(S_1\) and
\(S_2\) for \(\sigma\) given by Proposition~\ref{prop:local-correspondence}.
Since \(\phi\) is Galois equivariant, it induces a bijection
\[
 \begin{aligned}
 \overline{\phi}:S_1&\xrightarrow{\sim}S_2,\\
 \widetilde v|_{K_1}&\longmapsto\phi(\widetilde v)|_{K_2}.
 \end{aligned}
\]
By \eqref{eq:canonical-gamma}, \(\sigma\) induces a \(\Z_p\)-linear
isomorphism
\[
 \overline{\sigma}:\Gamma_{K_1}\xrightarrow{\sim}\Gamma_{K_2}.
\]
In particular, \(\Gamma_{K_1}\) and \(\Gamma_{K_2}\) have the same
\(\Z_p\)-rank.

\begin{proposition}\label{prop:residue-degree-one}
Assume Conjecture~\ref{conj:schanuel} and suppose that
\(\operatorname{rank}_{\Z_p}\Gamma_{K_1}\ge2\).
Let \(q_i\) be rational primes, and let \(v_i\in S_i\cap P_{K_i,q_i}\)
be such that \(\overline{\phi}(v_1)=v_2\). If
\([(K_i)_{v_i}:\Q_{q_i}]=1\) for at least one \(i\), then
\(q_1=q_2\).
\end{proposition}

\begin{proof}
If \(q_i=p\) for some \(i\), then \(q_1=q_2=p\) by
Proposition~\ref{prop:local-correspondence}. Thus we may assume
\(q_1,q_2\ne p\).
Exchanging the indices if necessary, we may also assume that
\([(K_2)_{v_2}:\Q_{q_2}]=1\). Put \(q=q_2\), and suppose, to the
contrary, that \(q_1\ne q\).

We seek nonzero linear forms \(\psi_i\in V_{K_i}\) such that
\(\psi_1=\psi_2\circ\overline{\sigma}\) and \(\psi_1(\gamma_{v_1})=0\).
To apply Lemma~\ref{lem:log-independence}, we shall choose their
coefficients in a field \(E\) generated over \(\Q\) by \(p\)-adic
logarithms of algebraic numbers that are units at all primes above
\(p\) or \(q\).

\medskip
\noindent\emph{Comparison via the cyclotomic character.}
By the group-theoretic characterization of \(w_{K,p}\)
recalled in \S\ref{subsec:frob-values}, we have
\[
 w_{K_2,p}\circ\overline{\sigma}=w_{K_1,p}.
\]
Let \(w_i\in S_i\smallsetminus P_{K_i,p}\) be such that
\(\overline{\phi}(w_1)=w_2\). Since \(\overline{\sigma}\) identifies
their decomposition groups in \(\Gamma_{K_i}\), we have
\[
 \overline{\sigma}(\Z_p\gamma_{w_1})=\Z_p\gamma_{w_2}.
\]
Thus \(\overline{\sigma}(\gamma_{w_1})\) is a \(\Z_p^\times\)-multiple
of \(\gamma_{w_2}\). Applying \(\log_p\circ w_{K_2,p}\) and using
\eqref{eq:main-cyclo}, we obtain
\begin{equation}\label{eq:comparison}
 \overline{\sigma}(\gamma_{w_1})=u_{w_1}\gamma_{w_2},
 \qquad u_{w_1}:=\frac{\log_p\mathrm{N}w_1}{\log_p\mathrm{N}w_2}\in\Z_p^\times.
\end{equation}

\medskip
\noindent\emph{Choice of the field \(E\).}
Let \(L/K_1\) be the finite extension corresponding to the quotient
\(\Gamma_{K_1}/p\Gamma_{K_1}\).
Since \([K_1(\mu_p):K_1]\) is prime to \(p\), the Chebotarev density
theorem for \(L(\mu_p)/K_1\) gives infinitely many primes of \(K_1\)
splitting completely in \(K_1(\mu_p)\) with any prescribed Frobenius
in \(G(L/K_1)\).
Thus we can choose a finite set \(T_1\subset S_1\) such that
\begin{enumerate}
 \item[\textup{(i)}] the elements \(\gamma_w\) for \(w\in T_1\) form a
 \(\Z_p\)-basis of \(\Gamma_{K_1}\), and
 \item[\textup{(ii)}] neither \(T_1\) nor \(T_2:=\overline{\phi}(T_1)\)
 contains a prime above \(p\) or \(q\).
\end{enumerate}
Indeed, for \textup{(i)} it suffices to prescribe a basis modulo \(p\),
and \textup{(ii)} excludes only finitely many primes.
Put \(t=\#T_1=\operatorname{rank}_{\Z_p}\Gamma_{K_1}\).
Write \(T_i=\{w_{i,1},\ldots,w_{i,t}\}\), with
\(w_{2,k}=\overline{\phi}(w_{1,k})\) for \(1\le k\le t\), and put
\(u_k=u_{w_{1,k}}\).

Choose a finite Galois extension \(F/\Q\) containing \(K_1K_2\).
Put \(d_i=[K_i:\Q]\) and let
\(\tau_{i,1},\ldots,\tau_{i,d_i}:K_i\hookrightarrow\C_p\) be the
distinct embeddings. Identify \(F\) with its image under \(\iota\),
so that \(\tau_{i,j}(K_i)\subset F\).
By the finiteness of the ideal class groups, we can choose
\(s\in\Z_{>0}\) and \(a_i,b_{i,k}\in K_i^\times\) such that
\[
 (a_i)=v_i^s,\qquad (b_{i,k})=w_{i,k}^s\quad(1\le k\le t).
\]
For each \(i\), choose a system of fundamental units
\(\varepsilon_{i,1},\ldots,\varepsilon_{i,m_i}\) of \(K_i\), where
\(m_i=r_1(K_i)+r_2(K_i)-1\), and put
\[
 \mathcal B_i=\{\varepsilon_{i,1},\ldots,\varepsilon_{i,m_i},
                 b_{i,1},\ldots,b_{i,t}\}.
\]
Adjoin \(a_1\) to \(\mathcal B_1\), and put
\[
 E=\Q\bigl(\log_p\tau_{i,j}(b)\mid
          i=1,2,\ 1\le j\le d_i,\ b\in\mathcal B_i\bigr).
\]
Since \(q_1\notin\{p,q\}\), it follows from \textup{(ii)} that every
\(\tau_{i,j}(b)\) occurring in the definition of \(E\) is a unit at
all primes of \(F\) above \(p\) or \(q\).
By \eqref{eq:frob-values} and \eqref{eq:comparison}, we have
\[
 u_k=\frac{\sum_{j=1}^{d_1}\log_p\tau_{1,j}(b_{1,k})}
          {\sum_{j=1}^{d_2}\log_p\tau_{2,j}(b_{2,k})}\in E^\times
 \qquad(1\le k\le t).
\]

\medskip
\noindent\emph{Construction of the linear forms.}
To obtain the desired pair \((\psi_1,\psi_2)\), it suffices to find a nonzero
vector
\[
 \mathbf c=(c_{1,1},\ldots,c_{1,d_1},c_{2,1},\ldots,c_{2,d_2})^{\mathrm{t}}
 \in E^{d_1+d_2}
\]
satisfying the following conditions.
For \(i=1,2\), we require the unknown coefficients
\(c_{i,1},\ldots,c_{i,d_i}\) to satisfy the unit relations
in \eqref{eq:ann-units} for \(K_i\).
These coefficients then determine a unique linear form
\(\psi_i\in V_{K_i}\) with \(f_{\psi_i}=\sum_{j=1}^{d_i} c_{i,j}\tau_{i,j}\),
as in \S\ref{subsec:linear-forms}.
We further require \(\psi_1=\psi_2\circ\overline{\sigma}\) and
\(\psi_1(\gamma_{v_1})=0\).
By condition \textup{(i)} on \(T_1\) and \eqref{eq:comparison},
these two conditions are equivalent to
\[
 \psi_1(\gamma_{w_{1,k}})=u_k\psi_2(\gamma_{w_{2,k}})
 \quad(1\le k\le t),\qquad
 \psi_1(\gamma_{v_1})=0.
\]
The resulting homogeneous linear system is \(M\mathbf c=0\),
where \(M\) is the following \((m_1+m_2+t+1)\times(d_1+d_2)\)
matrix with entries in \(E\).
{\small\setlength{\arraycolsep}{1.5pt}\renewcommand{\arraystretch}{1.26}
\[
 \left(\begin{array}{@{}ccc@{\hspace{3pt}}|@{\hspace{3pt}}ccc@{}}
 \log_p\tau_{1,1}(\varepsilon_{1,1})&\cdots&\log_p\tau_{1,d_1}(\varepsilon_{1,1})&0&\cdots&0\\
 \vdots&&\vdots&\vdots&&\vdots\\
 \log_p\tau_{1,1}(\varepsilon_{1,m_1})&\cdots&\log_p\tau_{1,d_1}(\varepsilon_{1,m_1})&0&\cdots&0\\[1.4pt] \hline\noalign{\vskip 1pt}
 0&\cdots&0&\log_p\tau_{2,1}(\varepsilon_{2,1})&\cdots&\log_p\tau_{2,d_2}(\varepsilon_{2,1})\\
 \vdots&&\vdots&\vdots&&\vdots\\
 0&\cdots&0&\log_p\tau_{2,1}(\varepsilon_{2,m_2})&\cdots&\log_p\tau_{2,d_2}(\varepsilon_{2,m_2})\\[1.4pt] \hline\noalign{\vskip 1pt}
 \log_p\tau_{1,1}(b_{1,1})&\cdots&\log_p\tau_{1,d_1}(b_{1,1})&-u_1\log_p\tau_{2,1}(b_{2,1})&\cdots&-u_1\log_p\tau_{2,d_2}(b_{2,1})\\
 \vdots&&\vdots&\vdots&&\vdots\\
 \log_p\tau_{1,1}(b_{1,t})&\cdots&\log_p\tau_{1,d_1}(b_{1,t})&-u_t\log_p\tau_{2,1}(b_{2,t})&\cdots&-u_t\log_p\tau_{2,d_2}(b_{2,t})\\[1.4pt] \hline\noalign{\vskip 1pt}
 \log_p\tau_{1,1}(a_1)&\cdots&\log_p\tau_{1,d_1}(a_1)&0&\cdots&0
 \end{array}\right).
\]}
The vertical line separates the \(d_1\) columns for \(\psi_1\) from
the \(d_2\) columns for \(\psi_2\).
The first \(m_1\) rows and the next \(m_2\) impose the equations
in \eqref{eq:ann-units} for \(K_1\) and \(K_2\), respectively.
It suffices to use fundamental units since \(\log_p\) vanishes on
roots of unity.
If \(m_i=0\), the corresponding block is omitted.
By \eqref{eq:frob-values}, the next \(t\) rows impose the conditions
\[
 \psi_1(\gamma_{w_{1,k}})=u_k\psi_2(\gamma_{w_{2,k}})
 \qquad(1\le k\le t),
\]
and the last row imposes the condition \(\psi_1(\gamma_{v_1})=0\).

Thus each solution over \(\C_p\) determines a pair
\((\psi_1,\psi_2)\in V_{K_1}\times V_{K_2}\).
Projection onto the first factor induces a \(\C_p\)-linear isomorphism
\[
 \ker_{\C_p}M\xrightarrow{\sim}
 \{\psi\in V_{K_1}\mid\psi(\gamma_{v_1})=0\},
 \qquad \mathbf c\longmapsto\psi_1.
\]
Its inverse sends \(\psi\) to the coefficient vector of
\((\psi,\psi\circ\overline{\sigma}^{-1})\).
We have
\[
 \dim_{\C_p}\{\psi\in V_{K_1}\mid\psi(\gamma_{v_1})=0\}
 \geq \dim_{\C_p}V_{K_1}-1=t-1.
\]
Since \(M\) has entries in \(E\), it has the same rank over \(E\)
and \(\C_p\). Hence
\[
 \dim_E\ker_E M=\dim_{\C_p}\ker_{\C_p}M\geq t-1\geq1.
\]
Choose a nonzero vector \(\mathbf c\in\ker_E M\).
The corresponding forms \(\psi_1\) and
\(\psi_2=\psi_1\circ\overline{\sigma}^{-1}\) are both nonzero.

\medskip
\noindent\emph{Recovering the residue characteristics.}
Since \(\overline{\sigma}(\Z_p\gamma_{v_1})=\Z_p\gamma_{v_2}\), the equality
\(\psi_1(\gamma_{v_1})=0\) implies \(\psi_2(\gamma_{v_2})=0\).
Thus \eqref{eq:frob-values} gives a nontrivial \(E\)-linear relation
\[
 \sum_{j=1}^{d_2} c_{2,j}\log_p\tau_{2,j}(a_2)=0.
\]
By Lemma~\ref{lem:degree-one-supports}, the elements
\(\tau_{2,j}(a_2)\) have nonempty, pairwise disjoint supports in
\(F\) above \(q\). Since every \(\tau_{i,j}(b)\) occurring in the
definition of \(E\) is a unit at all primes above \(q\),
Lemma~\ref{lem:log-independence} rules out this relation.
Hence \(q_1=q_2\), as desired.
\end{proof}

\begin{proposition}\label{prop:residue}
Assume Conjecture~\ref{conj:schanuel} and suppose that at least one
of \(K_1,K_2\) has a complex prime. Then for every finite Galois
extension \(F/\Q\) containing \(K_1K_2(\mu_p)\), the local
correspondence \(\phi\) restricts to a local correspondence between
\(\cs(F/\Q)(K_1)\) and \(\cs(F/\Q)(K_2)\) satisfying conditions
\textup{(Char)} and \textup{(Deg)}. In particular,
\[
 [K_1:\Q]=[K_2:\Q].
\]
\end{proposition}

\begin{proof}
By the rank inequality at the beginning of \S\ref{sec:cft},
the common \(\Z_p\)-rank of the \(\Gamma_{K_i}\) is at least two.
Let \(F\) be as in the statement and \(q\in\cs(F/\Q)\).
Since \(K_1K_2(\mu_p)\subset F\), we have \(\mu_p\subset\Q_q\)
and \([(K_i)_v:\Q_q]=1\) for every \(v\in P_{K_i,q}\).
Thus \(P_{K_i,q}\subset S_i\), and applying
Proposition~\ref{prop:residue-degree-one} in both directions gives
\[
 \overline{\phi}(P_{K_1,q})=P_{K_2,q}.
\]
This proves \textup{(Char)} for the restricted correspondence,
and \textup{(Deg)} follows from the local degree calculation above.

Such a \(q\) exists by the Chebotarev density theorem.
Counting the primes above \(q\) gives
\[
 [K_1:\Q]=\#P_{K_1,q}=\#P_{K_2,q}=[K_2:\Q],
\]
as desired.
\end{proof}

\section{Proofs of the main results}\label{sec:main}

\subsection{The pro-\texorpdfstring{$p$}{p} version of the Neukirch--Uchida theorem}

\begin{theorem}\label{thm:pro-p}
Let \(p\) be a prime number and assume the weak \(p\)-adic Schanuel
conjecture (Conjecture~\ref{conj:schanuel}). Let \(K_1\) and \(K_2\) be
number fields. Suppose that \(p=2\) or that at least one of \(K_1,K_2\)
has a complex prime. Then the canonical map
\[
\begin{aligned}
 \Iso(K_2^{(p)}/K_2,K_1^{(p)}/K_1)&\longrightarrow
       \Iso(G_{K_1}^{(p)},G_{K_2}^{(p)}),\\
 \tau&\longmapsto\big(g\longmapsto\tau^{-1}g\tau\big)
\end{aligned}
\]
is bijective.
\end{theorem}

\begin{proof}
Fix an isomorphism
\(\sigma:G_{K_1}^{(p)}\xrightarrow{\sim}G_{K_2}^{(p)}\), and let
\(\phi\) be the local correspondence of
Proposition~\ref{prop:local-correspondence} for \(\sigma\).
We first show that, for some finite Galois extension \(F/\Q\)
containing \(K_1K_2(\mu_p)\), \(\phi\) restricts to a local
correspondence between \(S(K_1)\) and \(S(K_2)\) satisfying
\textup{(Char)}, where
\[
 S=\cs(F/\Q).
\]
If at least one of \(K_1,K_2\) has a complex prime, this follows
immediately from Proposition~\ref{prop:residue}.

Suppose that both \(K_1\) and \(K_2\) are totally real. Then \(p=2\).
Let \(L_1=K_1(\sqrt{-1})\) and let \(L_2/K_2\) be the corresponding
quadratic extension under \(\sigma\). By \cite[Lemma~3.2(i)]{Shi},
\(\phi\) is also a local correspondence for the restriction
\[
 \sigma|_{G_{L_1}^{(2)}}:G_{L_1}^{(2)}\xrightarrow{\sim}G_{L_2}^{(2)}.
\]
Choose a finite Galois extension \(F/\Q\) containing \(L_1L_2\).
Since \(L_1\) has a complex prime, Proposition~\ref{prop:residue}
shows that \(\phi\) restricts to a local correspondence between
\(S(L_1)\) and \(S(L_2)\) satisfying \textup{(Char)}.
Hence \(\phi\) also restricts to a local correspondence between
\(S(K_1)\) and \(S(K_2)\) satisfying \textup{(Char)}.

We now apply \cite[Proposition~7.7]{Shi} with the full class of finite
\(p\)-groups on both sides. Condition~(a) holds by hypothesis,
and we have just verified~(b). Conditions~(c) and~(d) follow from
the definition of \(S\) and the Chebotarev density theorem.
Thus \(\sigma\) is induced by a unique isomorphism in
\(\Iso(K_2^{(p)}/K_2,K_1^{(p)}/K_1)\).
\end{proof}

\begin{remark}\label{rem:three-step}
In view of the methods of Sa\"idi and Tamagawa \cite{ST}, the author
expects that, under the hypotheses of Theorem~\ref{thm:pro-p}, the
number fields \(K_1\) and \(K_2\) are isomorphic whenever the maximal
\(3\)-step solvable quotients of \(G_{K_1}^{(p)}\) and \(G_{K_2}^{(p)}\)
are isomorphic.
\end{remark}

\subsection{\texorpdfstring{$p$}{p}-closed Galois extensions}

\begin{theorem}\label{thm:main}
Let \(p\) be a prime number and assume the weak \(p\)-adic Schanuel
conjecture (Conjecture~\ref{conj:schanuel}). Let \(K_1\) and \(K_2\) be
number fields. For \(i=1,2\), let \(\Omega_i/K_i\) be a Galois
extension such that \(\Omega_i\) is \(p\)-closed. Suppose that at
least one of \(\Omega_1,\Omega_2\) has a complex prime. Then the
canonical map
\[
\begin{aligned}
 \Iso(\Omega_2/K_2,\Omega_1/K_1)&\longrightarrow
       \Iso\big(G(\Omega_1/K_1),G(\Omega_2/K_2)\big),\\
 \tau&\longmapsto\big(g\longmapsto\tau^{-1}g\tau\big)
\end{aligned}
\]
is bijective.
\end{theorem}

\begin{proof}
The proof is the same as that of \cite[Corollary~7.3]{Shi}, with
\(\Sigma=\{p\}\) and Theorem~\ref{thm:pro-p} in place of
\cite[Theorem~7.1]{Shi}.
Let \(\sigma:G(\Omega_1/K_1)\xrightarrow{\sim}G(\Omega_2/K_2)\)
be an isomorphism. For an open normal subgroup \(U_1\) of
\(G(\Omega_1/K_1)\), put \(U_2=\sigma(U_1)\) and
\(L_i=\Omega_i^{U_i}\) for \(i=1,2\).
We need only observe that if \(\Omega_i\) has a complex prime,
then so does \(L_i\) for every sufficiently small \(U_1\).
Thus, by \eqref{eq:open-prop},
Theorem~\ref{thm:pro-p} applies to the isomorphism
\[
 U_1^{(p)}\simeq G_{L_1}^{(p)}
 \xrightarrow{\sim}G_{L_2}^{(p)}\simeq U_2^{(p)}
\]
induced by \(\sigma\).
This suffices since such open normal subgroups form a cofinal system.
\end{proof}

\subsection{Maximal pro-\texorpdfstring{$\mathcal C$}{C} extensions}

Recall that a class of finite groups is called \emph{full} if it is
closed under subgroups, quotients and extensions.
For a full class \(\mathcal C\) and a number field \(K\), the
\emph{maximal pro-\(\mathcal C\) extension} \(K^{\mathcal C}\) of \(K\)
is the compositum of all finite Galois extensions \(L/K\) with
\(G(L/K)\in\mathcal C\). We write \(G_K^{\mathcal C}=G(K^{\mathcal C}/K)\)
for the maximal pro-\(\mathcal C\) quotient of \(G_K\).

\begin{corollary}\label{cor:fullclass}
Let \(p\) be a prime number and assume the weak \(p\)-adic Schanuel
conjecture (Conjecture~\ref{conj:schanuel}). Let \(K_1\) and \(K_2\) be
number fields. For \(i=1,2\), let \(\mathcal C_i\) be a full class
of finite groups containing \(\Z/p\Z\). Suppose that at least one of
\(K_1^{\mathcal C_1},K_2^{\mathcal C_2}\) has a complex prime.
Then the canonical map
\[
\begin{aligned}
 \Iso(K_2^{\mathcal C_2}/K_2,K_1^{\mathcal C_1}/K_1)&\longrightarrow
 \Iso(G_{K_1}^{\mathcal C_1},G_{K_2}^{\mathcal C_2}),\\
 \tau&\longmapsto\big(g\longmapsto\tau^{-1}g\tau\big)
\end{aligned}
\]
is bijective.
\end{corollary}

\begin{proof}
The assertion follows from Theorem~\ref{thm:main}.
\end{proof}

\begin{corollary}\label{cor:outer}
Suppose that the hypotheses of Corollary~\ref{cor:fullclass} hold with
\(\mathcal C_1=\mathcal C_2\), and write \(\mathcal C\) for this common class.
Then extension of field isomorphisms and conjugation give a canonical
bijection
\[
 \Iso(K_2,K_1)\xrightarrow{\sim}
 \operatorname{OutIso}(G_{K_1}^{\mathcal C},G_{K_2}^{\mathcal C}).
\]
\end{corollary}

\begin{proof}
Taking quotients by \(G_{K_2}^{\mathcal C}\) on both sides of the
bijection in Corollary~\ref{cor:fullclass} gives the desired bijection
(cf.~\cite[Corollary~7.5]{Shi}).
\end{proof}

\subsection{Maximal pronilpotent extensions}

Let \(K\) be a number field, and let \(K^{\mathrm{nil}}\) be its
maximal pronilpotent extension. Put
\(G_K^{\mathrm{nil}}=G(K^{\mathrm{nil}}/K)\), the maximal pronilpotent
quotient of \(G_K\).

\begin{lemma}\label{lem:nil-product}
We have a canonical isomorphism
\begin{equation}\label{eq:nil-product}
             G_K^{\mathrm{nil}}\xrightarrow{\sim}
                         \prod_{\ell}G_K^{(\ell)},
\end{equation}
where \(\ell\) ranges over all prime numbers.
\end{lemma}

\begin{proof}
Every finite nilpotent group is the direct product of its Sylow
subgroups. Taking inverse limits gives the assertion.
\end{proof}

\begin{corollary}\label{cor:nil}
Assume the weak \(2\)-adic Schanuel conjecture
(Conjecture~\ref{conj:schanuel} for \(p=2\)).
Two number fields have isomorphic maximal pronilpotent Galois groups
if and only if the fields are isomorphic.
\end{corollary}

\begin{proof}
Let \(K_1\) and \(K_2\) be number fields.
An isomorphism \(G_{K_1}^{\mathrm{nil}}\xrightarrow{\sim}
G_{K_2}^{\mathrm{nil}}\) induces an isomorphism between their maximal
pro-\(2\) quotients. By \eqref{eq:nil-product}, these are
precisely \(G_{K_i}^{(2)}\), so that
\[
 G_{K_1}^{(2)}\xrightarrow{\sim}G_{K_2}^{(2)}.
\]
Applying Theorem~\ref{thm:pro-p} with \(p=2\)
and restricting the resulting field isomorphism to the base
fields gives an isomorphism \(K_2\xrightarrow{\sim}K_1\).
Conversely, such a field isomorphism extends to their maximal
pronilpotent extensions and induces an isomorphism of their
Galois groups.
\end{proof}

\begin{remark}\label{rem:kp}
Let \(K\) and \(L\) be two distinct imaginary quadratic fields whose
discriminants belong to
\[
 \{-11,-19,-43,-67,-163\}.
\]
Koymans and Pagano proved that the maximal \(2\)-step nilpotent
quotients of \(G_K\) and \(G_L\) are isomorphic
(\cite[Corollary~1.3]{KP}). They further conjectured that
\(G_K^{\mathrm{nil}}\simeq G_L^{\mathrm{nil}}\)
(\cite[Conjecture~1.6]{KP}).
For each prime number \(p\), they also conjectured that
\(G_K^{(p)}\simeq G_L^{(p)}\) for any two imaginary quadratic fields
\(K\) and \(L\) satisfying the hypotheses of \cite[Theorem~1.2]{KP}
(\cite[Conjecture~1.7]{KP}).
However, under Conjecture~\ref{conj:schanuel},
Theorem~\ref{thm:pro-p} rules out both conjectured isomorphisms
whenever \(K\not\simeq L\).
\end{remark}

For a profinite group \(G\), we endow \(\operatorname{Aut}(G)\)
with the compact-open topology and \(\operatorname{Out}(G)\) with
the quotient topology.

\begin{remark}\label{rem:nil-strong}
For every number field \(K\), the canonical map
\[
 \operatorname{Aut}(K)\longrightarrow
 \operatorname{Out}(G_K^{\mathrm{nil}})
\]
is injective. If \(\operatorname{Aut}(K)\ne 1\), then
\(\operatorname{Out}(G_K^{\mathrm{nil}})\) has cardinality \(2^{\aleph_0}\)
and the map is not surjective.

Indeed, for each prime number \(\ell\), the canonical map
\[
 \operatorname{Aut}(K)\longrightarrow
 \operatorname{Out}(G_K^{(\ell)})
\]
is injective by \cite[Proposition~1.5]{Shi}.
Since each factor in \eqref{eq:nil-product} is characteristic,
restriction to the factors gives a canonical isomorphism of
topological groups
\[
 \operatorname{Out}(G_K^{\mathrm{nil}})
 \xrightarrow{\sim}
 \prod_{\ell}\operatorname{Out}(G_K^{(\ell)}).
\]
Under this identification, the canonical map for \(G_K^{\mathrm{nil}}\)
is the composite
\[
 \operatorname{Aut}(K)
 \xrightarrow{\Delta}
 \prod_{\ell}\operatorname{Aut}(K)
 \hookrightarrow
 \prod_{\ell}\operatorname{Out}(G_K^{(\ell)}),
\]
where \(\Delta\) is the diagonal map and the second arrow is the
product of the injections above. This proves injectivity.

If \(\operatorname{Aut}(K)\ne 1\), then \(\Delta\) is not surjective,
so neither is the canonical map. In this case,
\(\prod_{\ell}\operatorname{Aut}(K)\) has cardinality \(2^{\aleph_0}\),
giving the lower bound. For the upper bound, observe that
\(G_K^{\mathrm{nil}}\) is second countable and hence has cardinality
at most \(2^{\aleph_0}\), and that each continuous automorphism is
determined by its values on a countable dense subset.

Moreover, under the hypotheses of the following corollary, we can
determine \(\operatorname{Out}(G_K^{\mathrm{nil}})\) explicitly.
\end{remark}

\begin{corollary}\label{cor:nil-out}
Let \(K\) be a number field with a complex prime. Assume the weak
\(\ell\)-adic Schanuel conjecture (Conjecture~\ref{conj:schanuel}
with \(p=\ell\)) for every prime number \(\ell\).
Then there is a canonical isomorphism of profinite groups
\[
 \prod_{\ell}\operatorname{Aut}(K)
 \xrightarrow{\sim}
 \operatorname{Out}(G_K^{\mathrm{nil}})
\]
which maps the diagonal subgroup onto the image of the canonical map
\(\operatorname{Aut}(K)\to\operatorname{Out}(G_K^{\mathrm{nil}})\).
\end{corollary}

\begin{proof}
For each prime \(\ell\), apply Corollary~\ref{cor:outer} to the
full class of finite \(\ell\)-groups. Precomposing the resulting
bijection with inversion on \(\operatorname{Aut}(K)\) gives a
group isomorphism
\[
 \operatorname{Aut}(K)\xrightarrow{\sim}
 \operatorname{Out}(G_K^{(\ell)}).
\]
Since each \(\operatorname{Out}(G_K^{(\ell)})\) is finite,
the assertion follows by taking the product over all primes
\(\ell\) and applying Remark~\ref{rem:nil-strong}.
\end{proof}

\addtocontents{toc}{\protect\setcounter{tocdepth}{0}}
\section*{AI Use Declaration}
This work grew out of the author's idea of combining and extending
the methods of \cite{Shi} and \cite{Tak} to study the pro-\(p\) version
of the Neukirch--Uchida theorem. The author obtained the proof
through discussions with OpenAI's ChatGPT. In preparing the
manuscript, the author also used ChatGPT to draft and revise the
text and to review the arguments.
The author takes full responsibility for the mathematical content
and correctness of the paper.

\end{document}